\documentclass[12pt,a4paper]{article}
\usepackage{amsmath,amssymb,amsthm,amsfonts}
\usepackage{physics}
\usepackage{mathrsfs}

\newtheorem{theorem}{Theorem}[section]

\newtheorem{corollary}{Corollary}[section]
\newtheorem{remark}{Remark}[section]

\newcommand{\RR}{\mathbb{R}}
\newcommand{\Rn}{\mathbb{R}^n}
\newcommand{\Sn}{S^{n-1}}
\newcommand{\ZZ}{\mathbb{Z}}

\usepackage[colorlinks=true,urlcolor=blue,linkcolor=black,citecolor=black]{hyperref}
\begin{document}

\title{Rough Kernel Oscillatory Integral Operators with Polynomial and Fractional Phases}
\author{Shen Jiawei$^{1*}$ and Shen Xiaojing$^{2}$\\[8pt]
\small $^{1*}$School of Mathematics and Computational Science, Xiangtan\\
\small University, Xiangtan, 411105, Hunan, China.\\
\small $^{2}$School of Mathematics and Computational Science, Xiangtan\\
\small University, Xiangtan, 411105, Hunan, China.\\[12pt]
\small $^{*}$Corresponding author. E-mail: \href{mailto:safe633@163.com}{safe633@163.com}\\
\small Contributing author. E-mail: \href{mailto:shenxjing00@163.com}{shenxjing00@163.com}}
\date{}
\maketitle

\begin{abstract}
In the paper, we consider the operator
\[
\mathcal{T}_{P,\Omega}^* f(x):=
\sup_{N\in\mathbb{R}}
\left|
\mathrm{p.v.}\int_{\mathbb{R}^n}
f(x-y)\frac{\Omega(y)}{|y|^n}
e^{i(N|y|+P(|y|))}\,dy
\right|.
\]
where \(P(r)=\sum_{k=2}^d a_k r^k\)is a real polynomial on \(\mathbb{R}\), and \(\Omega\) is homogeneous of degree zero on \(\mathbb{R}^n\) with mean value zero on the unit sphere \(S^{n-1}\). Under the assumption \(\Omega\in H^1(S^{n-1})\), we establish the \(L^p\)(\( 1<p<\infty \))-boundedness of the operator and present its applications,with a bound depending only on $n$, $p$, and the
number $m$ of monomials in $P$, but independent of the coefficients
$a_j$ and the exponents $\alpha_j$. This improving and extend some known results.
\end{abstract}

\section{Introduction}



In 1966, Carleson proved the almost everywhere convergence of Fourier series, with the proof relying on the weak \( (2,2) \) boundedness of the Carleson operator
\[
\mathcal{C}^*f(x)=\sup_{\lambda\in\mathbb{R}}\left|\int_{-\pi}^{\pi}\frac{e^{-i\lambda t}f(t)}{x-t}\,dt\right|.
\]
Hunt subsequently extended the result to \( L^p(\mathbb{T}) \) (\( 1<p<\infty \)). In 1970, Sj\"olin studied the higher-dimensional analogue of the Carleson operator. Let \( K \) be an appropriate Calder\'on-Zygmund kernel on \( \mathbb{R}^n \), and define
\[
S^*(f)(x)=\sup_{\lambda\in\mathbb{R}^n}\left|\int_{\mathbb{R}^n} e^{-i\lambda\cdot y}K(y)f(x-y)\,dy\right|.
\]
Sj\"olin proved that \( S^* \) is bounded on \( L^p(\Rn) \) when \( K \) satisfies homogeneity, cancellation, and suitable smoothness. In 2001, Stein and Wainger made an important generalization of Sj\"olin's result: they replaced the linear phase \( \lambda\cdot y \) with a general polynomial phase \( P_\lambda(y) \). Let
\[
P_\lambda(x)=\sum_{2\le|\alpha|\le d}\lambda_\alpha x^\alpha
\]
be a polynomial with no constant or linear terms, and define
\[
T_\lambda f(x)=\int_{\mathbb{R}^n} e^{iP_\lambda(y)}K(y)f(x-y)\,dy,
\qquad
T^*f(x)=\sup_{\lambda}|T_\lambda f(x)|.
\]
They proved that \( T^* \) is bounded on \( L^p \) when \( K \) satisfies a \( C^1 \) smoothness condition. 

Now, let \(n\ge 2\), and let \(S^{n-1}\) denote the unit sphere in \(\mathbb{R}^n\)with the normalized Lebesgue measure $d\sigma$. Suppose that $\Omega$ satisfies the following conditions: 
\begin{enumerate}
    \item $\Omega \in L^1({S}^{n-1})$;
    \item  $\Omega(\lambda x)=\Omega(x) \ (\lambda,x\neq 0)$;
    \item  \begin{align}\label{Integral_Zero}
\int_{\mathbb{S}^{n-1}} \Omega(x') d\sigma(x') = 0,   
\end{align}
where $x'=\frac{x}{|x|}(x\neq0 ).$   
\end{enumerate}
 
Ding and Liu further extended the Stein-Wainger result to the rough kernel setting. Let
\[
Q_\lambda(r)=\sum_{2\le k\le d}\lambda_k r^k,\qquad K(y)=\frac{\Omega(y)}{|y|^n},
\]
and define
\[
T^*f(x)=\sup_{\lambda}\left|\int_{\mathbb{R}^n} e^{iQ_\lambda(|y|)}\frac{\Omega(y)}{|y|^n}f(x-y)\,dy\right|.
\]They proved that $T_{\Omega}^{*}$ is bounded on
$L^p(\mathbb R^n)$ for $1<p<\infty$, provided that
$\Omega\in H^1(S^{n-1})$, with bounds independent of the
coefficients of $Q_{\lambda}$.

Recently,Guo
\cite{Guo2017} considered the oscillatory Hilbert transform
\[
H_Pf(x)
=
\operatorname{p.v.}
\int_{\mathbb R}
f(x-t)e^{iP(t)}\,\frac{dt}{t},
\]
where
\[
P(t)
=
\sum_{j=1}^{m}a_jt^{\alpha_j},
\qquad
1<\alpha_1<\cdots<\alpha_m.
\]
He proved that
\[
\|H_Pf\|_{L^2(\mathbb R)}
\le
C_m\|f\|_{L^2(\mathbb R)},
\]
where $C_m$ depends only on the number $m$ of monomials and is
independent of the coefficients $a_j$ and the exponents
$\alpha_j$. Ma, Wang, and Wu \cite{MaWangWu2024} subsequently extended this
phenomenon to oscillatory singular integrals with rough kernels. 
More precisely, for
\[
T_{P,\Omega}f(x)
=
\operatorname{p.v.}
\int_{\mathbb R^n}
f(x-y)\frac{\Omega(y)}{|y|^n}
e^{iP(|y|)}\,dy,
\]
they obtained weighted $L^p$ estimates under the assumption
$\Omega\in H^1(S^{n-1})$.

On the other hand, Ramos \cite{Ramos2021} studied the independently
modulated operator
\[
\mathcal C_Pf(x)
=
\sup_{N\in\mathbb R}
\left|
\operatorname{p.v.}
\int_{\mathbb R}
f(x-t)e^{i(Nt+P(t))}\,\frac{dt}{t}
\right|,
\]
where $P$ is a fixed real polynomial. He proved that
$\mathcal C_P$ is bounded on $L^p(\mathbb R)$ for
$1<p<\infty$, with bounds depending only on $p$ and the degree of
$P$, but independent of its coefficients. His argument combines
Guo's dominant-monomial decomposition with estimates for the
quadratic Carleson operator and a $TT^*$ argument.

Motivated by these results, based on Ding and Liu's work,  we consider the following operators:
\[
\mathcal{T}_{P,\Omega}^* f(x)=
\sup_{N\in\mathbb{R}}
\left|
\mathrm{p.v.}\int_{\mathbb{R}^n} f(x-y)\frac{\Omega(y)}{|y|^n}
e^{i(N|y|+P(|y|))}\,dy
\right|
\] 
where \( P(r)=\sum_{k=2}^d a_k r^k \) is a real polynomial,which extends the phase from the pure polynomial \(Q(|y|)\) to \( N|y|0+P(|y|).\) And we get the following estimate:

\begin{theorem}\label{thm:main}
Let $n\ge 2$, $d\in\mathbb{N}$, and let $\Omega\in H^1(S^{n-1})$ be homogeneous of degree zero on $\mathbb{R}^n$ satisfying the cancellation condition 
be a real polynomial. Define the Carleson-type maximal operator
\[
\mathcal{T}_{P,\Omega}^* f(x):=
\sup_{N\in\mathbb{R}}
\left|
\mathrm{p.v.}\int_{\mathbb{R}^n}
f(x-y)\frac{\Omega(y)}{|y|^n}
e^{i(N|y|+P(|y|))}\,dy
\right|,
\]
where \( P(r)=\sum_{k=2}^d a_k r^k \) is a real polynomial on $\mathbb{R}$.
Then for every $1<p<\infty$, there exists a constant $C_{d,p}$ depending only on $d$ and $p$ such that
\[
\|\mathcal{T}_{P,\Omega}^* f\|_{L^p(\mathbb{R}^n)}
\le C_{d,p}\|\Omega\|_{H^1(S^{n-1})}\|f\|_{L^p(\mathbb{R}^n)}
\]
for all $f\in L^p(\mathbb{R}^n)$. The constant $C_{d,p}$ is independent of $N\in\mathbb{R}$ and the coefficients $\{a_k\}_{k=2}^d$.
\end{theorem}

\begin{remark}
The following embedding relations hold among function spaces on \( S^{n-1} \):
\[
C^1(S^{n-1})\subsetneq L^\infty(S^{n-1})\subsetneq L^q(S^{n-1})\,(1<q<\infty)\subsetneq H^1(S^{n-1})\subsetneq L^1(S^{n-1}).
\]
\end{remark}

\begin{remark}
The operator studied by Ding and Liu involves polynomial phases
without a linear term. In contrast, the operator considered here
contains an additional linear modulation $N|y|$ and takes the
supremum over $N\in\mathbb R$. This brings the problem closer to
the setting of the original works of Fefferman and Carleson and
yields a Carleson-type extension of the Ding--Liu theorem, with
bounds depending only on the number of monomials in $P$ and
independent of their coefficients and exponents.
\end{remark}

We next give two applications to singular Radon transforms. Let $f$
be a function on $\mathbb R^n\times\mathbb R$, and consider
\[
T_{\Omega,P}f(x,y)
=
\operatorname{p.v.}
\int_{\mathbb R^n}
\frac{\Omega(z)}{|z|^n}
f\bigl(x-z,y-P(z)\bigr)\,dz.
\]
As a consequence of Theorem \ref{thm:main} and Plancherel's theorem,
we obtain the following corollaries

\begin{corollary}\label{cor:linear}
Let $P(r)=\sum_{k=2}^d a_k r^k$ be a real polynomial, and let $N:\mathbb{R}^n\to\mathbb{R}$ be a measurable function. Define the Radon-type rough kernel operator
\[
T_1 f(x,y):=
\mathrm{p.v.}\int_{\mathbb{R}^n}
f(x-z,\; y-P(|z|))\frac{\Omega(z)}{|z|^n}
e^{iN(x)|z|}\,dz,
\qquad (x,y)\in\mathbb{R}^n\times\mathbb{R}.
\]
Then there exists a constant $C_{d,n}$ depending only on $d$ and $n$ such that
\[
\|T_1 f\|_{L^2(\mathbb{R}^{n+1})}
\le C_{d,n}\|\Omega\|_{H^1(S^{n-1})}\|f\|_{L^2(\mathbb{R}^{n+1})}.
\]
The constant is independent of the measurable function $N$ and the coefficients $\{a_k\}$.
\end{corollary}

\begin{corollary}\label{cor:linear-var}
Let $P(r)=\sum_{k=2}^d a_k r^k$ be a real polynomial, and let $v:\mathbb{R}^n\to\mathbb{R}$ be measurable. Define
\[
T_2 f(x,y):=
\mathrm{p.v.}\int_{\mathbb{R}^n}
f(x-z,\; y-v(x)|z|-P(|z|))\frac{\Omega(z)}{|z|^n}\,dz,
\qquad (x,y)\in\mathbb{R}^n\times\mathbb{R}.
\]
Then there exists a constant $C_{d,n}$ depending only on $d$ and $n$ such that
\[
\|T_2 f\|_{L^2(\mathbb{R}^{n+1})}
\le C_{d,n}\|\Omega\|_{H^1(S^{n-1})}\|f\|_{L^2(\mathbb{R}^{n+1})}.
\]
The constant is independent of the measurable function $v$ and the coefficients $\{a_k\}$.
\end{corollary}

The remainder of the paper is organized as follows. In Section 2, we
prove Theorem \ref{thm:main}. Section 3 is devoted to applications to
singular Radon transforms. In the Appendix, we give the fractional
phase extension.

\section{Proof of Theorem 1.1}\label{sec:proof-main}

Begin with a polar coordinate reduction, we have 
\[
T_{P,\Omega,N} f(x)=
\int_{\Sn}\Omega(y')
\left[
\int_0^\infty \frac{e^{i(Nr+P(r))}}{r} f(x-ry')\,dr
\right] d\sigma(y').
\]
Now, let $\psi\in C_0^\infty(\RR_+)$ be supported in $[1/4,1]$ and satisfy $\sum_{l\in\ZZ}\psi(2^{-l}r)=1$ for all $r>0$. Set $\psi_l(r)=\psi(2^{-l}r),$ and 
\[
T_{P,\Omega,N} f(x)=\sum_{l\in\ZZ}T_{l,N}f(x),
\]
where
\[
T_{l,N} f(x):=
\int_{\Sn}\Omega(y')
\left[
\int_0^\infty \frac{e^{i(Nr+P(r))}}{r}\psi_l(r) f(x-ry')\,dr
\right] d\sigma(y').
\]

By Guo's idea\cite{Guo2017} ,
We now introduce the collections of bad and good scales. Let \[C_d:=2^{10d!}.\] For $3\le j<k\le d$ with $a_ka_\ell\neq 0$, define the first class of bad scales
\[
\mathcal{S}_{\mathrm{bad}}^{(1)}(j,k):=
\left\{
l\in\ZZ:
2^{-C_d}\le \frac{|a_j|2^{jl}}{|a_k|2^{kl}}
\le 2^{C_d}
\right\},
\]
and the second class
\[
\mathcal{S}_{\mathrm{bad}}^{(2)}(j,k):=
\left\{
l\in\ZZ:
2^{-C_d}\le
\frac{|a_j|j(j-1)2^{(j-2)l}}{|a_k|k(k-1)2^{(k-2)l}}
\le 2^{C_d}
\right\}.
\]
Let
\[
\mathcal{S}_{\mathrm{bad}}:=
\bigcup_{3\le j<k\le d}
\left(
\mathcal{S}_{\mathrm{bad}}^{(1)}(j,k)\cup\mathcal{S}_{\mathrm{bad}}^{(2)}(j,k)
\right),
\qquad
\mathcal{S}_{\mathrm{good}}:=\ZZ\setminus\mathcal{S}_{\mathrm{bad}}.
\]
So 
\[
\sup_N |T_{P,\Omega,N} f(x)|
\le \sup_N\left|\sum_{l\in\mathcal{S}_{\mathrm{good}}}T_{l,N}f(x)\right|
+ \sup_N\left|\sum_{l\in\mathcal{S}_{\mathrm{bad}}}T_{l,N}f(x)\right|.
\]

For $l\in\mathcal{S}_{\mathrm{bad}}$, it yields
\[
\begin{aligned}
|T_{l,N} f(x)|
&\le
\int_{\Sn}|\Omega(y')|
\left[
\int_{2^{l-1}}^{2^{l+1}}\frac{|f(x-ry')|}{r}\,dr
\right] d\sigma(y') \\
&\le 3\int_{\Sn}|\Omega(y')|M_{y'}f(x)\,d\sigma(y').
\end{aligned}
\]
Here,fixing a direction $y'\in S^{n-1}$, define the directional maximal function
\[
M_{y'} f(x):=\sup_{R>0}\frac1R\int_0^R |f(x-ty')|\,dt.
\]

The cardinality of $\mathcal{S}_{\mathrm{bad}}$ is uniformly bounded, with the bound depending only on $d$; see \cite{Guo2017}.
\[
\sup_N|\sum_{l\in\mathcal{S}_{\mathrm{bad}}}T_{l,N}f(x)|
\le 3 C(d)\int_{\Sn}|\Omega(y')|M_{y'}f(x)\,d\sigma(y').
\]
Recalling Duoandikoetxea's result\cite{Duoandikoetxea1993} on the directional maximal function, we obtain
\[
\left\|\sup_N|\sum_{l\in\mathcal{S}_{\mathrm{bad}}}T_{l,N}f(x)|
\right\|_{L^p}
\le C(d,p)\|\Omega\|_{H^1(\Sn)}\|f\|_{L^p}.
\]

We now turn to the good scales. The set
$\mathcal{S}_{\mathrm{good}}$ is the union of at most $2d^2$
connected components. On each connected component, there exist
indices
\[
k_1,k_2\in\{3,\ldots,d\}
\]
such that $a_{k_1}r^{k_1}$ dominates $\widetilde P(r)$, while
\[
b_{k_2}r^{k_2-3},
\qquad
b_{k_2}:=k_2(k_2-1)(k_2-2)a_{k_2},
\]
dominates $\widetilde P^{(3)}(r)$.

We denote such a connected component by
$\mathcal{S}_{\mathrm{good}}(k_1,k_2)$. For every
$l\in\mathcal{S}_{\mathrm{good}}(k_1,k_2)$ and
\[
r\in[\lambda_d^{\,l-2},\lambda_d^{\,l+1}],
\]
we have
\[
\frac{1}{2}\bigl(1-d2^{-C_d}\bigr)
 |a_{k_1}|r^{k_1}
\le
|\widetilde P(r)|
\le
2\bigl(1+d2^{-C_d}\bigr)
 |a_{k_1}|r^{k_1},
\]
and
\[
\frac{1}{2}\bigl(1-d2^{-C_d}\bigr)
 |b_{k_2}|r^{k_2-3}
\le
|\widetilde P^{(3)}(r)|
\le
2\bigl(1+d2^{-C_d}\bigr)
 |b_{k_2}|r^{k_2-3}.
\]

By taking $C_d$ sufficiently large, we obtain
\begin{equation}\label{eq:good-dominance}
 |\widetilde P(r)|
 \le 8|a_{k_1}|r^{k_1},
 \qquad
 |\widetilde P^{(3)}(r)|
 \ge \frac18 |b_{k_2}|r^{k_2-3}.
\end{equation}

For a fixed connected component
$\mathcal{S}_{\mathrm{good}}(k_1,k_2)$, define
\[
\Phi_{k_1,k_2}(r)
:=
\sum_{l\in\mathcal{S}_{\mathrm{good}}(k_1,k_2)}
\psi_l(r).
\]
The contribution associated with this component is
\[
T_N^{k_1,k_2}f(x)
:=
\int_{S^{n-1}}\Omega(\theta)
\int_0^\infty
e^{i(Nr+P(r))}
\Phi_{k_1,k_2}(r)
f(x-r\theta)\,
\frac{dr}{r}\,d\sigma(\theta).
\]
Since $\mathcal{S}_{\mathrm{good}}$ has at most $2d^2$
connected components, it is enough to prove that
\begin{equation}\label{eq:component-goal}
\left\|
\sup_{N\in\mathbb R}
\left|T_N^{k_1,k_2}f\right|
\right\|_{L^p(\mathbb R^n)}
\le
C_{d,p}
\|\Omega\|_{H^1(S^{n-1})}
\|f\|_{L^p(\mathbb R^n)}
\end{equation}
uniformly for every component
$\mathcal{S}_{\mathrm{good}}(k_1,k_2)$.

Fix a connected component
$\mathcal{S}_{\mathrm{good}}(k_1,k_2)$. After the second scale
decomposition, we write
\[
T_N^{k_1,k_2}f
=
\sum_{i\in\mathbb Z}T_{i,N}^{k_1,k_2}f.
\]
On the support of $\varphi_i^{k_1}$, we have
\[
r\sim \lambda_{k_1}^{i}=2^{i/k_1},
\]
and hence
\[
|a_{k_1}|r^{k_1}\sim |a_{k_1}|2^i.
\]
Choose $i_0\in\mathbb Z$ such that
\[
1\le |a_{k_1}|2^{i_0}<2.
\]
We split the operator into its low- and high-frequency parts:
\[
T_N^{k_1,k_2}f
=
\sum_{i\le i_0}T_{i,N}^{k_1,k_2}f
+
\sum_{i>i_0}T_{i,N}^{k_1,k_2}f.
\]

\medskip
\noindent\textbf{Low-frequency contribution.}
Suppose that $i\le i_0$. Recalling that
\[
P(r)=a_2r^2+\widetilde P(r),
\]
we use the identity
\[
e^{iP(r)}
=
e^{ia_2r^2}
+
e^{ia_2r^2}\bigl(e^{i\widetilde P(r)}-1\bigr).
\]
Accordingly, we decompose
\[
T_{i,N}^{k_1,k_2}f
=
T_{i,N}^{\mathrm{main}}f
+
T_{i,N}^{\mathrm{err}}f,
\]
where
\[
\begin{aligned}
T_{i,N}^{\mathrm{main}}f(x)
:={}&
\int_{S^{n-1}}\Omega(\theta)
\int_0^\infty
e^{i(Nr+a_2r^2)}
\Phi_{k_1,k_2}(r)
\varphi_i^{k_1}(r) \\
&\hspace{40mm}\times
f(x-r\theta)\,
\frac{dr}{r}\,d\sigma(\theta),
\end{aligned}
\]
and
\[
\begin{aligned}
T_{i,N}^{\mathrm{err}}f(x)
:={}&
\int_{S^{n-1}}\Omega(\theta)
\int_0^\infty
e^{i(Nr+a_2r^2)}
\bigl(e^{i\widetilde P(r)}-1\bigr) \\
&\hspace{14mm}\times
\Phi_{k_1,k_2}(r)
\varphi_i^{k_1}(r)
f(x-r\theta)\,
\frac{dr}{r}\,d\sigma(\theta).
\end{aligned}
\]

We first estimate the error term. By the dominant-monomial
property,
\[
|\widetilde P(r)|
\le
8|a_{k_1}|r^{k_1}
\]
on the support of
$\Phi_{k_1,k_2}\varphi_i^{k_1}$. Since
\[
r\sim 2^{i/k_1},
\]
we obtain
\[
|\widetilde P(r)|
\le
C|a_{k_1}|2^i.
\]
The choice of $i_0$ gives
\[
|a_{k_1}|2^i
\le
2^{i-i_0+1},
\qquad i\le i_0.
\]
Therefore,
\[
\bigl|e^{i\widetilde P(r)}-1\bigr|
\le
|\widetilde P(r)|
\le
C2^{i-i_0}.
\]
It follows that
\[
\sup_{N\in\mathbb R}
|T_{i,N}^{\mathrm{err}}f(x)|
\le
C2^{i-i_0}
\int_{S^{n-1}}
|\Omega(\theta)|M_\theta f(x)\,
d\sigma(\theta),
\]
where
\[
M_\theta f(x)
:=
\sup_{R>0}
\frac1R
\int_0^R|f(x-r\theta)|\,dr.
\]
Summing over $i\le i_0$ and using
\[
\sum_{i\le i_0}2^{i-i_0}
=
\sum_{m=0}^{\infty}2^{-m}
=2,
\]
we obtain
\[
\sum_{i\le i_0}
\sup_{N\in\mathbb R}
|T_{i,N}^{\mathrm{err}}f(x)|
\le
C
\int_{S^{n-1}}
|\Omega(\theta)|M_\theta f(x)\,
d\sigma(\theta).
\]
Then,

\begin{equation}\label{eq:low-error}
\left\|
\sum_{i\le i_0}
\sup_{N\in\mathbb R}
|T_{i,N}^{\mathrm{err}}f|
\right\|_{L^p(\mathbb R^n)}
\le
C_p
\|\Omega\|_{H^1(S^{n-1})}
\|f\|_{L^p(\mathbb R^n)}.
\end{equation}

For the main term, set
\[
\Phi_{\mathrm{low}}(r)
:=
\sum_{l\in
\mathcal{S}_{\mathrm{good}}^{\mathrm{low}}(k_1,k_2)}
\psi_l(r).
\]
Since $\mathcal{S}_{\mathrm{good}}(k_1,k_2)$ is a connected
component, $\Phi_{\mathrm{low}}$ is a smooth cutoff associated with
an interval of scales. Therefore,
\[
\begin{aligned}
&\sum_{l\in
\mathcal{S}_{\mathrm{good}}^{\mathrm{low}}(k_1,k_2)}
T_{l,N}^{\mathrm{main}}f(x) \\
&\qquad =
\int_{S^{n-1}}\Omega(\theta)
\int_0^\infty
e^{i(Nr+a_2r^2)}
\Phi_{\mathrm{low}}(r)
f(x-r\theta)\,
\frac{dr}{r}\,d\sigma(\theta).
\end{aligned}
\]

As in Ramos, the cutoff $\Phi_{\mathrm{low}}$ may be compared with
a smooth truncation of an interval. The difference consists of a
uniformly bounded number of boundary-scale terms, each of which is
controlled by
\[
C\int_{S^{n-1}}
|\Omega(\theta)|M_\theta f(x)\,d\sigma(\theta).
\]
It therefore remains to estimate the smoothly truncated quadratic
term
\[
\mathcal T_{\mathrm{core},N}f(x)
:=
\int_{S^{n-1}}\Omega(\theta)
\int_0^\infty
e^{i(Nr+a_2r^2)}
\chi(r)f(x-r\theta)\,
\frac{dr}{r}\,d\sigma(\theta),
\]
where $\chi$ is a smooth cutoff associated with an interval of
radial scales.

Fix $\theta\in S^{n-1}$. Write
\[
x=z+s\theta,
\qquad
s\in\mathbb R,
\qquad
z\in\theta^\perp.
\]
This decomposition is unique and satisfies
\[
dx=ds\,dz.
\]
For each fixed $z\in\theta^\perp$, define
\[
h_{z,\theta}(s)
:=
f(z+s\theta).
\]
Then
\[
f(x-r\theta)
=
h_{z,\theta}(s-r).
\]
Consequently, the operator along each fixed direction $\theta$
reduces to
\[
\mathcal C_{\chi,a_2}h(s)
:=
\sup_{N\in\mathbb R}
\left|
\int_0^\infty
e^{i(Nr+a_2r^2)}
\chi(r)h(s-r)\,
\frac{dr}{r}
\right|.
\]
By the boundedness of the smoothly truncated quadratic Carleson
operator,
\[
\|\mathcal C_{\chi,a_2}h\|_{L^p(\mathbb R)}
\le
C_p\|h\|_{L^p(\mathbb R)},
\]
where $C_p$ is independent of $a_2$ and of the truncation interval.

Applying this estimate on each line parallel to $\theta$, followed
by Minkowski's inequality, gives
\[
\begin{aligned}
\left\|
\sup_{N\in\mathbb R}
|\mathcal T_{\mathrm{core},N}f|
\right\|_{L^p(\mathbb R^n)}
&\le
\int_{S^{n-1}}
|\Omega(\theta)|
\left(
\int_{\theta^\perp}
\|\mathcal C_{\chi,a_2}h_{z,\theta}\|_{L^p(\mathbb R)}^p
\,dz
\right)^{1/p}
d\sigma(\theta) \\
&\le
C_p
\int_{S^{n-1}}|\Omega(\theta)|\,d\sigma(\theta)
\left(
\int_{\theta^\perp}
\|h_{z,\theta}\|_{L^p(\mathbb R)}^p\,dz
\right)^{1/p} \\
&\le
C_p\|\Omega\|_{H^1(S^{n-1})}
\|f\|_{L^p(\mathbb R^n)}.
\end{aligned}
\]

Combining the core estimate, the boundary-scale estimate, and the
estimate for $T_{l,N}^{\mathrm{err}}$, we conclude that
\[
\left\|
\sup_{N\in\mathbb R}
\left|
\sum_{l\in
\mathcal{S}_{\mathrm{good}}^{\mathrm{low}}(k_1,k_2)}
T_{l,N}f
\right|
\right\|_{L^p(\mathbb R^n)}
\le
C_{d,p}
\|\Omega\|_{H^1(S^{n-1})}
\|f\|_{L^p(\mathbb R^n)}.
\]

We now introduce a second decomposition adapted to the dominant
monomial $a_{k_1}r^{k_1}$. Set
\[
\lambda_{k_1}:=2^{1/k_1}.
\]
Choose a nonnegative function
$\varphi_0^{k_1}\in C_c^\infty(\mathbb R_+)$ supported in
\[
[\lambda_{k_1}^{-2},\lambda_{k_1}]
\]
such that
\[
\sum_{i\in\mathbb Z}\varphi_i^{k_1}(r)=1,
\qquad r>0,
\]
where
\[
\varphi_i^{k_1}(r)
:=
\varphi_0^{k_1}
\left(\frac{r}{\lambda_{k_1}^{i}}\right).
\]
Consequently,
\[
T_N^{k_1,k_2}f(x)
=
\sum_{i\in\mathbb Z}
T_{i,N}^{k_1,k_2}f(x),
\]
where
\[
T_{i,N}^{k_1,k_2}f(x)
:=
\int_{S^{n-1}}\Omega(\theta)
\int_0^\infty
e^{i(Nr+P(r))}
\Phi_{k_1,k_2}(r)
\varphi_i^{k_1}(r)
f(x-r\theta)\,
\frac{dr}{r}\,d\sigma(\theta).
\]

\medskip
\noindent\textbf{High-frequency contribution.}
We now consider
\[
\sum_{i>i_0}T_{i,N}^{k_1,k_2}f.
\]
For $m\ge1$, set
\[
i=i_0+m
\]
and define the high-dimensional single-scale operator
\[
\mathcal T_{m,N}f(x)
:=
T_{i_0+m,N}^{k_1,k_2}f(x).
\]
Thus,
\[
\mathcal T_{m,N}f(x)
=
\int_{S^{n-1}}\Omega(\theta)
\int_0^\infty
e^{i(Nr+P(r))}
A_m(r)f(x-r\theta)\,
\frac{dr}{r}\,d\sigma(\theta),
\]
where
\[
A_m(r)
:=
\Phi_{k_1,k_2}(r)
\varphi_{i_0+m}^{k_1}(r).
\]

We first establish a uniform $L^p(\mathbb R^n)$ estimate. Since
$A_m$ is supported on a fixed multiple of the interval
\[
r\sim\lambda_{k_1}^{i_0+m},
\]
we have, uniformly in $N$,
\[
\begin{aligned}
|\mathcal T_{m,N}f(x)|
&\le
\int_{S^{n-1}}|\Omega(\theta)|
\int_0^\infty
|A_m(r)|\,|f(x-r\theta)|
\frac{dr}{r}\,d\sigma(\theta)\\
&\le
C\int_{S^{n-1}}
|\Omega(\theta)|M_\theta f(x)\,
d\sigma(\theta).
\end{aligned}
\]

Consequently,

\begin{equation}\label{eq:high-dimensional-Lp}
\left\|
\sup_{N\in\mathbb R}
|\mathcal T_{m,N}f|
\right\|_{L^p(\mathbb R^n)}
\le
C_p
\|\Omega\|_{L^1(S^{n-1})}
\|f\|_{L^p(\mathbb R^n)}
\end{equation}
for every $1<p<\infty$. 

The estimate \eqref{eq:high-dimensional-Lp} has no decay in $m$ and
therefore cannot be summed directly. To obtain a summable estimate,
we prove that there exists $\delta>0$, depending only on $d$, such
that
\begin{equation}\label{eq:high-dimensional-L2-decay}
\left\|
\sup_{N\in\mathbb R}
|\mathcal T_{m,N}f|
\right\|_{L^2(\mathbb R^n)}
\le
C_d2^{-\delta m}
\|\Omega\|_{L^1(S^{n-1})}
\|f\|_{L^2(\mathbb R^n)}.
\end{equation}

We now reduce the proof of
\eqref{eq:high-dimensional-L2-decay} to a one-dimensional estimate.
By the triangle inequality,
\[
\begin{aligned}
\sup_{N\in\mathbb R}
|\mathcal T_{m,N}f(x)|
\le
\int_{S^{n-1}}|\Omega(\theta)|
\sup_{N\in\mathbb R}
\left|
\int_0^\infty
e^{i(Nr+P(r))}
A_m(r)f(x-r\theta)\,
\frac{dr}{r}
\right|
d\sigma(\theta).
\end{aligned}
\]
Taking the $L^2(\mathbb R^n)$ norm and applying Minkowski's
inequality, we obtain
\[
\begin{aligned}
&
\left\|
\sup_{N\in\mathbb R}
|\mathcal T_{m,N}f|
\right\|_{L^2(\mathbb R^n)}
\\
&\quad\le
\int_{S^{n-1}}|\Omega(\theta)|
\left(
\int_{\mathbb R^n}
\sup_{N\in\mathbb R}
\left|
\int_0^\infty
e^{i(Nr+P(r))}
A_m(r)f(x-r\theta)\,
\frac{dr}{r}
\right|^2dx
\right)^{1/2}
d\sigma(\theta).
\end{aligned}
\]

Fix $\theta\in S^{n-1}$ and use the orthogonal decomposition
\[
x=z+s\theta,
\qquad
z\in\theta^\perp,
\qquad
s\in\mathbb R.
\]
For fixed $z\in\theta^\perp$, define
\[
h_{z,\theta}(s)
:=
f(z+s\theta).
\]
Since
\[
f(x-r\theta)=h_{z,\theta}(s-r)
\]
and $dx=ds\,dz$, the inner integral becomes
\[
\int_{\theta^\perp}
\int_{\mathbb R}
\sup_{N\in\mathbb R}
\left|
\int_0^\infty
e^{i(Nr+P(r))}
A_m(r)h_{z,\theta}(s-r)\,
\frac{dr}{r}
\right|^2
ds\,dz.
\]

For fixed $z$ and $\theta$, define the one-dimensional maximal
operator
\[
\mathfrak R_{m,z,\theta}^{*}h(s)
:=
\sup_{N\in\mathbb R}
\left|
\int_0^\infty
e^{i(Nr+P(r))}
A_m(r)h(s-r)\,
\frac{dr}{r}
\right|.
\]
Only at this stage do we linearize the supremum. By measurable
selection, there exists a measurable function
\[
N_{m,z,\theta}:\mathbb R\longrightarrow\mathbb R
\]
such that
\[
\mathfrak R_{m,z,\theta}^{*}h(s)
\le
2
\left|
\int_0^\infty
e^{i(N_{m,z,\theta}(s)r+P(r))}
A_m(r)h(s-r)\,
\frac{dr}{r}
\right|.
\]
Define
\[
\widetilde{\mathfrak R}_{m,z,\theta}h(s)
:=
\int_0^\infty
e^{i(N_{m,z,\theta}(s)r+P(r))}
A_m(r)h(s-r)\,
\frac{dr}{r}.
\]
It is therefore enough to prove the one-dimensional estimate
\begin{equation}\label{eq:one-dimensional-L2-decay}
\|
\widetilde{\mathfrak R}_{m,z,\theta}h
\|_{L^2(\mathbb R)}
\le
C_d2^{-\delta m}
\|h\|_{L^2(\mathbb R)}
\end{equation}
uniformly in $z$, $\theta$, and the measurable function
$N_{m,z,\theta}$.

Indeed, To prove \eqref{eq:one-dimensional-L2-decay}, we suppress the
indices $z$ and $\theta$ and write
\[
\mathfrak R_m h(s)
:=
\int_{\mathbb R}
e^{i(N(s)r+P(r))}
A_m(r)h(s-r)\,\frac{dr}{r},
\]
where $A_m$ is extended by zero to $\mathbb R$. Set
\[
\rho_m:=\lambda_{k_1}^{i_0+m}.
\]
The adjoint operator is given by
\[
\mathfrak R_m^*g(u)
=
\int_{\mathbb R}
e^{-i(N(u+r)r+P(r))}
\overline{A_m(r)}g(u+r)\,\frac{dr}{r}.
\]
Consequently,
\[
\mathfrak R_m\mathfrak R_m^*g(s)
=
\int_{\mathbb R}K_m(s,u)g(u)\,du,
\]
where
\[
\begin{aligned}
K_m(s,u)
=
\int_{\mathbb R}
&e^{i\{N(s)r-N(u)(r-s+u)
+P(r)-P(r-s+u)\}}\\
&\times
\frac{
A_m(r)\overline{A_m(r-s+u)}
}{
r(r-s+u)
}\,dr.
\end{aligned}
\]
Let
\[
r=\rho_mt,
\qquad
w:=\frac{s-u}{\rho_m},
\qquad
B_m(t):=A_m(\rho_mt).
\]
Then
\[
K_m(s,u)
=
\rho_m^{-1}
\int_{\mathbb R}
e^{i\Psi_m(s,u,t)}
\frac{
B_m(t)\overline{B_m(t-w)}
}{
t(t-w)
}\,dt,
\]
where
\[
\begin{aligned}
\Psi_m(s,u,t)
={}&
\rho_mN(s)t-\rho_mN(u)(t-w)\\
&+
P(\rho_mt)-P\bigl(\rho_m(t-w)\bigr).
\end{aligned}
\]
The functions $B_m$ are supported in a fixed compact subset of
$\mathbb R\setminus\{0\}$ and satisfy uniform smoothness estimates.
In particular, the kernel vanishes unless $|w|\le C$.

Write
\[
P(r)=a_2r^2+\widetilde P(r).
\]
The modulation terms are linear in $t$, while the second derivatives
of the two quadratic terms cancel. Hence,
\[
\partial_t^2\Psi_m(s,u,t)
=
\rho_m^2
\left[
\widetilde P''(\rho_mt)
-
\widetilde P''\bigl(\rho_m(t-w)\bigr)
\right].
\]
By the mean value theorem,
\[
\partial_t^2\Psi_m(s,u,t)
=
\rho_m^3w\,\widetilde P^{(3)}(\xi)
\]
for some $\xi$ between $\rho_mt$ and
$\rho_m(t-w)$. The dominant-monomial estimate on
$\mathcal S_{\mathrm{good}}(k_1,k_2)$ and the normalization
\[
1\le |a_{k_1}|2^{i_0}<2
\]
give
\begin{equation}\label{eq:phase-lower-bound}
\left|
\partial_t^2\Psi_m(s,u,t)
\right|
\ge
c_d2^m|w|.
\end{equation}

We split the kernel into the regions
$|w|\le2^{-m/10}$ and $|w|>2^{-m/10}$. On the first region, the
trivial estimate gives
\[
|K_m(s,u)|
\le
C\rho_m^{-1}
\mathbf 1_{\{|w|\le2^{-m/10}\}}.
\]
On the second region, van der Corput's lemma and
\eqref{eq:phase-lower-bound} yield
\[
|K_m(s,u)|
\le
C_d\rho_m^{-1}
(2^m|w|)^{-1/2}
\mathbf 1_{\{2^{-m/10}<|w|\le C\}}.
\]
Since $du=\rho_m\,dw$, it follows that
\[
\sup_s\int_{\mathbb R}|K_m(s,u)|\,du
\le
C_d2^{-m/10}.
\]
The same estimate holds with $s$ and $u$ interchanged. Therefore,
Schur's test gives
\[
\|
\mathfrak R_m\mathfrak R_m^*
\|_{L^2(\mathbb R)\to L^2(\mathbb R)}
\le
C_d2^{-m/10}.
\]
Thus,
\[
\|\mathfrak R_mh\|_{L^2(\mathbb R)}
\le
C_d2^{-m/20}\|h\|_{L^2(\mathbb R)}.
\]
This proves \eqref{eq:one-dimensional-L2-decay}, with
$\delta=1/20$.
Thus, \eqref{eq:high-dimensional-L2-decay} follows from the
one-dimensional estimate
\eqref{eq:one-dimensional-L2-decay}.

\section{Applications to Radon-Type Operators}

In this section, we prove Corollaries~1.1 and~1.2 by applying
Theorem~1.1 and Plancherel's theorem in the last variable. We use
the convention
\[
\widehat f(x,\xi)
:=
\int_{\mathbb R}f(x,y)e^{-2\pi iy\xi}\,dy.
\]

\subsection{Proof of Corollary~1.1}

Taking the Fourier transform of $T_1f$ in the $y$-variable gives
\[
\widehat{T_1f}(x,\xi)
=
\operatorname{p.v.}
\int_{\mathbb R^n}
\widehat f(x-z,\xi)
\frac{\Omega(z)}{|z|^n}
e^{iN(x)|z|}
e^{-2\pi i\xi P(|z|)}\,dz.
\]
Set
\[
P_\xi(r):=-2\pi\xi P(r).
\]
For every fixed $\xi\in\mathbb R$, $P_\xi$ is a polynomial of degree
at most $d$. Moreover, pointwise in $x$,
\[
\left|\widehat{T_1f}(x,\xi)\right|
\le
\mathcal T_{P_\xi,\Omega}^{*}
\bigl(\widehat f(\cdot,\xi)\bigr)(x).
\]
Theorem~1.1 therefore yields
\[
\|\widehat{T_1f}(\cdot,\xi)\|_{L^2(\mathbb R^n)}
\le
C_{n,d}
\|\Omega\|_{H^1(S^{n-1})}
\|\widehat f(\cdot,\xi)\|_{L^2(\mathbb R^n)}.
\]
The constant is independent of $\xi$, $N$, and the coefficients of
$P$. Integrating with respect to $\xi$ and applying Plancherel's
theorem, we obtain
\[
\begin{aligned}
\|T_1f\|_{L^2(\mathbb R^{n+1})}^2
&=
\int_{\mathbb R}
\|\widehat{T_1f}(\cdot,\xi)\|_{L^2(\mathbb R^n)}^2\,d\xi\\
&\le
C_{n,d}^2
\|\Omega\|_{H^1(S^{n-1})}^2
\int_{\mathbb R}
\|\widehat f(\cdot,\xi)\|_{L^2(\mathbb R^n)}^2\,d\xi\\
&=
C_{n,d}^2
\|\Omega\|_{H^1(S^{n-1})}^2
\|f\|_{L^2(\mathbb R^{n+1})}^2.
\end{aligned}
\]
Hence,
\[
\|T_1f\|_{L^2(\mathbb R^{n+1})}
\le
C_{n,d}
\|\Omega\|_{H^1(S^{n-1})}
\|f\|_{L^2(\mathbb R^{n+1})}.
\]
This proves Corollary~1.1.

\subsection{Proof of Corollary~1.2}

Taking the Fourier transform of $T_2f$ in the $y$-variable gives
\[
\widehat{T_2f}(x,\xi)
=
\operatorname{p.v.}
\int_{\mathbb R^n}
\widehat f(x-z,\xi)
\frac{\Omega(z)}{|z|^n}
e^{-2\pi i\xi v(x)|z|}
e^{-2\pi i\xi P(|z|)}\,dz.
\]
Define
\[
N_\xi(x):=-2\pi\xi v(x)
\]
and
\[
P_\xi(r):=-2\pi\xi P(r).
\]
Then
\[
\widehat{T_2f}(x,\xi)
=
\operatorname{p.v.}
\int_{\mathbb R^n}
\widehat f(x-z,\xi)
\frac{\Omega(z)}{|z|^n}
e^{i(N_\xi(x)|z|+P_\xi(|z|))}\,dz.
\]
Consequently,
\[
\left|\widehat{T_2f}(x,\xi)\right|
\le
\mathcal T_{P_\xi,\Omega}^{*}
\bigl(\widehat f(\cdot,\xi)\bigr)(x).
\]
Applying Theorem~1.1, we obtain
\[
\|\widehat{T_2f}(\cdot,\xi)\|_{L^2(\mathbb R^n)}
\le
C_{n,d}
\|\Omega\|_{H^1(S^{n-1})}
\|\widehat f(\cdot,\xi)\|_{L^2(\mathbb R^n)}.
\]
The constant is independent of $\xi$, the measurable function $v$,
and the coefficients of $P$. Therefore, Plancherel's theorem gives
\[
\begin{aligned}
\|T_2f\|_{L^2(\mathbb R^{n+1})}^2
&=
\int_{\mathbb R}
\|\widehat{T_2f}(\cdot,\xi)\|_{L^2(\mathbb R^n)}^2\,d\xi\\
&\le
C_{n,d}^2
\|\Omega\|_{H^1(S^{n-1})}^2
\int_{\mathbb R}
\|\widehat f(\cdot,\xi)\|_{L^2(\mathbb R^n)}^2\,d\xi\\
&=
C_{n,d}^2
\|\Omega\|_{H^1(S^{n-1})}^2
\|f\|_{L^2(\mathbb R^{n+1})}^2.
\end{aligned}
\]
Thus,
\[
\|T_2f\|_{L^2(\mathbb R^{n+1})}
\le
C_{n,d}
\|\Omega\|_{H^1(S^{n-1})}
\|f\|_{L^2(\mathbb R^{n+1})}.
\]
This proves Corollary~1.2.

\appendix

\section{Fractional Phases}\label{sec:fractional-phases}

In this appendix, we record a fractional-phase analogue of
Theorem~\ref{thm:main}. The proof follows the argument of Ramos
\cite[Section~3]{Ramos2021}.

\begin{theorem}\label{thm:fractional}
Let $n\ge2$, $1<p<\infty$, and
\[
\frac32\le\alpha\le\frac52.
\]
Suppose that $\Omega\in H^1(S^{n-1})$ is homogeneous of degree zero
and satisfies
\[
\int_{S^{n-1}}\Omega(\theta)\,d\sigma(\theta)=0.
\]
For $a\in\mathbb R$, define
\[
\mathcal T_{\alpha,a,\Omega}^{*}f(x)
:=
\sup_{N\in\mathbb R}
\left|
\operatorname{p.v.}
\int_{\mathbb R^n}
f(x-y)\frac{\Omega(y)}{|y|^n}
e^{i(N|y|+a|y|^\alpha)}\,dy
\right|.
\]
Then
\[
\|\mathcal T_{\alpha,a,\Omega}^{*}f\|_{L^p(\mathbb R^n)}
\le
C_{n,p}
\|\Omega\|_{H^1(S^{n-1})}
\|f\|_{L^p(\mathbb R^n)},
\]
where $C_{n,p}$ is independent of $a$ and $\alpha$.
\end{theorem}

\begin{proof}
The case $a=0$ follows from the classical Carleson theorem and the
slicing argument used in Section~\ref{sec:proof-main}. If $a\ne0$,
a dilation reduces the estimate to $|a|=1$. The two possible signs
are treated identically, so we consider the phase
\[
Nr+r^\alpha.
\]

Using polar coordinates, we write
\[
T_{\alpha,\Omega,N}f(x)
=
\int_{S^{n-1}}\Omega(\theta)
\int_0^\infty
e^{i(Nr+r^\alpha)}
f(x-r\theta)\,\frac{dr}{r}\,d\sigma(\theta).
\]
Let $\varphi\in C_c^\infty(\mathbb R_+)$ be nonnegative, supported
in $[1/2,2]$, and satisfy
\[
\sum_{\nu\in\mathbb Z}\varphi(2^{-\nu}r)=1,
\qquad r>0.
\]
Set
\[
\varphi_0(r):=\sum_{\nu\le0}\varphi(2^{-\nu}r).
\]
We decompose
\[
T_{\alpha,\Omega,N}
=
T_{\mathrm{low},N}
+
\sum_{\nu\ge1}T_{\nu,N},
\]
where
\[
T_{\mathrm{low},N}f(x)
=
\int_{S^{n-1}}\Omega(\theta)
\int_0^\infty
e^{i(Nr+r^\alpha)}
\varphi_0(r)f(x-r\theta)\,
\frac{dr}{r}\,d\sigma(\theta)
\]
and
\[
T_{\nu,N}f(x)
=
\int_{S^{n-1}}\Omega(\theta)
\int_0^\infty
e^{i(Nr+r^\alpha)}
\varphi(2^{-\nu}r)f(x-r\theta)\,
\frac{dr}{r}\,d\sigma(\theta).
\]

For the low-frequency term, write
\[
e^{ir^\alpha}=1+\bigl(e^{ir^\alpha}-1\bigr).
\]
The first term is a smoothly truncated Carleson operator. The
second is controlled by the directional maximal functions, since
\[
|e^{ir^\alpha}-1|\le r^\alpha
\]
on the support of $\varphi_0$. The slicing argument and the
one-dimensional Carleson theorem therefore give
\begin{equation}\label{eq:fractional-low}
\left\|
\sup_{N\in\mathbb R}|T_{\mathrm{low},N}f|
\right\|_{L^p(\mathbb R^n)}
\le
C_{n,p}
\|\Omega\|_{H^1(S^{n-1})}
\|f\|_{L^p(\mathbb R^n)}.
\end{equation}

We turn to the high-frequency terms. Taking absolute values inside
the integral gives, uniformly in $\nu$,
\begin{equation}\label{eq:fractional-uniform-Lq}
\left\|
\sup_{N\in\mathbb R}|T_{\nu,N}f|
\right\|_{L^q(\mathbb R^n)}
\le
C_q
\|\Omega\|_{L^1(S^{n-1})}
\|f\|_{L^q(\mathbb R^n)}
\end{equation}
for every $1<q<\infty$.

To obtain decay, fix $\theta\in S^{n-1}$ and write
\[
x=z+s\theta,
\qquad
z\in\theta^\perp,\quad s\in\mathbb R.
\]
For fixed $z$, set
\[
h_{z,\theta}(s):=f(z+s\theta).
\]
The corresponding one-dimensional maximal operator is
\[
\mathcal C_{\alpha,\nu}^{*}h(s)
:=
\sup_{N\in\mathbb R}
\left|
\int_0^\infty
e^{i(Nr+r^\alpha)}
\varphi(2^{-\nu}r)h(s-r)\,
\frac{dr}{r}
\right|.
\]
The supremum is linearized only after this one-dimensional
reduction.

Following Ramos, introduce
\[
\gamma_\nu
:=
\frac{2^{(1-\alpha/2)\nu}}
{\sqrt{\alpha(2^{\alpha-1}-1)}}
\]
and
\[
\beta_\nu
:=
2^\nu-\frac32\gamma_\nu.
\]
The interval $r\sim2^\nu$ is decomposed into subintervals of length
comparable to $\gamma_\nu$,
\[
r\sim\beta_\nu+j\gamma_\nu,
\qquad
0\le j\lesssim\frac{2^\nu}{\gamma_\nu}.
\]
On each such interval, $1/r$ is replaced by the reciprocal of its
center. The resulting error is controlled by the Hardy--Littlewood
maximal operator. The remaining part may be written as
\[
H_{\alpha,\nu}h
=
\sum_j
\frac{1}{\beta_\nu+(j+1)\gamma_\nu}
T_{\nu,j,\alpha}h.
\]
In particular,
\begin{equation}\label{eq:fractional-pointwise}
|H_{\alpha,\nu}h(s)|
\le C Mh(s).
\end{equation}

We now apply the wave-packet decomposition of Ramos
\cite[Section~3]{Ramos2021}. The spatial and modulation
decompositions at the reciprocal scales $\gamma_\nu$ and
$\gamma_\nu^{-1}$, together with
\cite[Lemma~1]{Ramos2021}, yield constants
$C,\varepsilon>0$ such that
\begin{equation}\label{eq:ramos-black-box}
\|H_{\alpha,\nu}h\|_{L^2(\mathbb R)}
\le
C2^{-\varepsilon\nu}
\|h\|_{L^2(\mathbb R)}
\end{equation}
uniformly for
\[
\frac32\le\alpha\le\frac52,
\]
uniformly in the measurable linearizing function. The same estimate
holds for the positive-half-line version above, since Ramos's
decomposition applies separately on the two half-lines.

Combining the maximal-function error with
\eqref{eq:ramos-black-box}, and then returning to $\mathbb R^n$
through the slice decomposition, yields
\begin{equation}\label{eq:fractional-L2}
\left\|
\sup_{N\in\mathbb R}|T_{\nu,N}f|
\right\|_{L^2(\mathbb R^n)}
\le
C2^{-\varepsilon\nu}
\|\Omega\|_{H^1(S^{n-1})}
\|f\|_{L^2(\mathbb R^n)}.
\end{equation}

For fixed $1<p<\infty$, interpolate
\eqref{eq:fractional-L2} with
\eqref{eq:fractional-uniform-Lq}, choosing $q$ so that $p$ lies
strictly between $2$ and $q$. We obtain
\[
\left\|
\sup_{N\in\mathbb R}|T_{\nu,N}f|
\right\|_{L^p(\mathbb R^n)}
\le
C_p2^{-\varepsilon_p\nu}
\|\Omega\|_{H^1(S^{n-1})}
\|f\|_{L^p(\mathbb R^n)}
\]
and  complete the proof.
\end{proof}

\section*{Declaration of AI Use}
We used AI solely to polish the English language of this manuscript.

\end{document}